\documentclass[11pt, letterpaper, reqno]{amsart}
\usepackage{t1enc}
\usepackage[latin1]{inputenc}
\usepackage[english]{babel}
\usepackage{amsmath,amsthm}
\usepackage{amsfonts}
\usepackage{latexsym}
\usepackage{float}
\usepackage[natural]{xcolor}
\usepackage{algpseudocode}
\usepackage{amssymb}
\usepackage{enumerate}
\usepackage{enumitem}
\usepackage{multirow}
\usepackage{xcolor}
\usepackage[colorlinks,linkcolor=blue]{hyperref}
\usepackage{lineno}
\usepackage{setspace}
\usepackage{fullpage}
\usepackage{bm}
\usepackage{lineno}
\usepackage{indentfirst}
\usepackage[letterpaper, margin=1in]{geometry} 
\usepackage{setspace}
\usepackage{comment}
\usepackage{listings}
\usepackage[ruled, linesnumbered, vlined]{algorithm2e}
\SetKwInOut{Input}{Input}
\SetKwInOut{Output}{Output}
\SetKw{KwRet}{return}
\theoremstyle{plain}

\numberwithin{equation}{section}
\newtheorem{thm}{Theorem}[section]
\newtheorem{theorem}[thm]{Theorem}
\newtheorem{conjecture}[thm]{Conjecture}
\newtheorem{lemma}[thm]{Lemma}
\newtheorem{corollary}[thm]{Corollary}
\newtheorem{proposition}[thm]{Proposition}

\theoremstyle{definition}
\newtheorem{construction}[thm]{Construction}

\newtheorem{question}[thm]{Question}

\newtheorem{remark}[thm]{Remark}

\newtheorem{definition}[thm]{Definition}
\newtheorem{claim}[thm]{Claim}
\newtheorem{fact}[thm]{Fact}

\newtheorem{example}[thm]{Example}

\newtheorem{defn-thm}[thm]{Definition-Theorem}

\newcommand{\btheorem}{\begin{theorem}}
	\newcommand{\etheorem}{\end{theorem}}
\newcommand{\bconjecture}{\begin{conjecture}}
	\newcommand{\econjecture}{\end{conjecture}}
\newcommand{\bproposition}{\begin{proposition}}
	\newcommand{\eproposition}{\end{proposition}}
\newcommand{\bdefinition}{\begin{definition}}
	\newcommand{\edefinition}{\end{definition}}
\newcommand{\bcorollary}{\begin{corollary}}
	\newcommand{\ecorollary}{\end{corollary}}
\newcommand{\bproof}{\begin{proof}}
	\newcommand{\eproof}{\end{proof}}
\newcommand{\bclaim}{\begin{claim}}
	\newcommand{\eclaim}{\end{claim}}
\newcommand{\bquestion}{\begin{question}}
	\newcommand{\equestion}{\end{question}}
\newcommand{\bfact}{\begin{fact}}
	\newcommand{\efact}{\end{fact}}
\newcommand{\bremark}{\begin{remark}}
	\newcommand{\eremark}{\end{remark}}
\newcommand{\eexample}{\end{example}}
\newcommand{\bexample}{\begin{example}}

\newcommand{\elemma}{\end{lemma}}
\newcommand{\blemma}{\begin{lemma}}

\newcommand{\beq}{\begin{equation}}
	\newcommand{\eeq}{\end{equation}}

\newcommand{\mathify}[1]{\ifmmode{#1}\else\mbox{$#1$}\fi}
\newcommand{\bigO}O

\renewcommand{\vec}[1]{{\mathbf #1}}

\newcommand{\remove}[1]{{}}

\begin{document}
\title{Perfect Matchings in Dense $k$-Complexes}
\author{Jie Han}
\thanks{J. Han was partially supported by the National Natural Science Foundation of China (12371341) and the Fundamental Research Funds for the Central Universities.}

\author{Jingwen Zhao}
\address{School of Mathematics and Statistics and Center of Applied Mathematics, Beijing Institute of Technology, Beijing, China, 100081. 
Email: {\tt \{han.jie|jingwen.zhao\}@bit.edu.cn}.}

\begin{abstract}
Keevash and Mycroft [Mem. Amer. Math. Soc., 2015] developed a structural theory for perfect matchings in dense $k$-complexes, identifying space barriers and divisibility barriers as the main obstructions.
In this paper, we refine their results by showing that, when space barriers are excluded, the existence of a perfect matching is equivalent to the solubility of a robust edge-lattice by a matching of bounded size.
As a consequence, we obtain a polynomial-time algorithm for deciding the existence of perfect matchings under a slightly stronger degree sequence condition.
Our proof combines the lattice-based absorbing method with a bound on the order of a relative coset group.
\end{abstract}

\maketitle

\section{Introduction}

For \(k\ge2\), a \(k\)-uniform hypergraph, or \(k\)-\textit{graph}, is a hypergraph in which every edge has size \(k\).
A \textit{matching} is a collection of pairwise vertex-disjoint edges, and it is \textit{perfect} if it covers every vertex.
Thus \(k\mid n\) is a necessary condition for an \(n\)-vertex \(k\)-graph to contain a perfect matching.
Determining the existence of perfect matchings is a fundamental problem in combinatorics.
For graphs, Tutte~\cite{tutte1947factorization} characterized those containing a perfect matching, and Edmonds~\cite{edmonds1965paths} gave a polynomial-time algorithm for finding one.
For \(k\ge3\), however, deciding whether a \(k\)-graph contains a perfect matching is \(\mathsf{NP}\)-complete~\cite{karp2009reducibility}.

This motivates the study of sufficient conditions for perfect matchings, particularly minimum degree conditions, often called Dirac-type conditions.
The \textit{minimum codegree} of a \(k\)-graph is the minimum number of edges containing any given \((k-1)\)-set of vertices.
R\"odl, Ruci\'nski and Szemer\'edi~\cite{rodl2009perfect} determined the exact minimum codegree threshold for perfect matchings in $n$-vertex \(k\)-graphs for all sufficiently large $n$ divisible by $k$.
Below this threshold, one may still ask whether the existence of a perfect matching can be decided efficiently.
Keevash, Knox and Mycroft~\cite{keevash2013polynomial} proved that, for every fixed \(k\ge3\) and \(\gamma>0\), this decision problem is polynomial-time solvable for \(n\)-vertex \(k\)-graphs with minimum codegree at least \(n/k+\gamma n\).
Han~\cite{han2017decision} subsequently established the same conclusion for $k$-graphs with minimum codegree at least $n/k$.
Han and Keevash~\cite{han2026finding} extended this result to $k$-graphs with minimum codegree at least $n/k-c$, where $0\le c=O_k(\log n)$.
In contrast, Szyma\'nska~\cite{szymanska2013complexity} showed that for every fixed $k\ge3$ and $0\le\delta<1/k$, the problem remains NP-complete even for $k$-graphs with minimum codegree at least $\delta n$.

A more general setting is that of \(k\)-\textit{complexes}.
A \(k\)-complex \(J\) is a hypergraph in which every edge has size at most \(k\), and every subset of an edge also belongs to \(J\). 
In this setting, minimum degree conditions are naturally expressed in terms of degree sequences. 
Keevash and Mycroft~\cite{keevash2015geometric} developed a geometric theory for perfect matchings in \(k\)-complexes. 
Their structural results show that, under suitable degree conditions, a complex either contains a perfect matching in its \(k\)-th level or exhibits one of two types of obstruction, known as space barriers and divisibility barriers.
Subsequently, Han~\cite{han2021perfect} gave a new proof of these results using the lattice-based absorbing method, avoiding the use of the hypergraph regularity method and the hypergraph blow-up lemma used in the original proof~\cite{keevash2015geometric}.

In this paper, we refine this structural description into a necessary and sufficient condition for the existence of a perfect matching when space barriers are excluded. 
Informally, a perfect matching exists if and only if there is a matching of bounded size whose removal leaves the vertex counts
in a suitable partition satisfying certain divisibility conditions.
In the nonpartite setting, this bound depends only on $k$.
Under a slightly stronger degree sequence condition, space barriers are automatically excluded, yielding a polynomial-time decision algorithm.
We also extend this characterization to the partite setting and, more generally, to the allocation framework of Keevash and Mycroft.
In these settings, the resulting perfect matching can be chosen to approximately respect prescribed proportions of edge types.

\section{Main Results}\label{sec:main_results}

\subsection{Degree Sequences and Barriers}

For a positive integer $m$, we write $[m]:=\{1,\ldots,m\}$. 
A \(k\)-system \(J\) is a hypergraph whose edges have size at most \(k\).
A \(k\)-complex is a \(k\)-system closed under taking subsets.
For \(0\le i\le k\), let \(J_i\) be the collection of all \(i\)-edges of \(J\).
We write \(J[S]\) for the system induced by \(S\subseteq V(J)\) and \(e(J_i[S])\) for the number of \(i\)-edges contained in \(S\).
For an \(i\)-edge \(e\in J_i\), where \(0\le i<k\), the degree \(\deg_J(e)\) is the number of \((i+1)\)-edges in \(J_{i+1}\) containing \(e\).
The minimum \(i\)-degree \(\delta_i(J)\) is the minimum degree over all \(i\)-edges in \(J_i\).
The \textit{degree sequence} of \(J\) is \(\delta(J):=(\delta_0(J),\ldots,\delta_{k-1}(J))\).
We compare degree sequences coordinatewise and take \(J_0=\{\emptyset\}\).
In particular, \(\delta_0(J)=|V(J)|\) means that every vertex of \(J\) is a \(1\)-edge. 
Unlike the usual minimum codegree of a $k$-graph, $\delta_{k-1}(J)$ is taken only over the $(k-1)$-edges present in $J$.

We recall two constructions of Keevash and Mycroft~\cite{keevash2015geometric} illustrating the two barriers to perfect matchings.

\begin{construction}[Space barrier]
Let \(V\) be a set of \(n\) vertices, \(p\in[k-1]\), and \(S\subseteq V\).
Let \(J=J(S,p)\) be the \(k\)-complex whose edges are all subsets of \(V\) of size at most \(k\) containing at most \(p\) vertices of \(S\).
Since every \(k\)-edge contains at most \(p\) vertices of \(S\), \(J_k\) contains no perfect matching whenever \(|S|>pn/k\).
\end{construction}

For $|S|=\lfloor pn/k\rfloor+1$ and sufficiently large $n$, this construction has degree sequence \(\delta(J)=(n,n-1,\ldots,n-(p-1),n-|S|,\ldots,n-|S|-(k-p-1)).\) 
This suggests $(n,(k-1)n/k,\ldots,n/k)$ as the natural degree-sequence benchmark for structural results on perfect matchings.

To describe the second construction, let \(\mathcal P=\{V_1,\ldots,V_d\}\) be a partition of a vertex set \(V\).
Every partition in this paper has an implicit order on its parts.
For \(S\subseteq V\), its \textit{index vector} is \(\vec i_{\mathcal P}(S):=(|S\cap V_1|,\ldots,|S\cap V_d|)\in\mathbb Z^d\).
We write \(\vec v|_i\) for the \(i\)-th coordinate of a vector \(\vec v\). 

\begin{construction}[Divisibility barrier]
Let \(\mathcal P\) be a partition of a vertex set \(V\) into $d$ parts and let \(L\) be a lattice in \(\mathbb Z^d\) such that \(\vec{i}_{\mathcal P}(V)\notin L\).
Let \(H\) be the \(k\)-graph on \(V\) whose edges are all \(k\)-sets \(e\) satisfying \(\vec{i}_{\mathcal P}(e)\in L\).
For any matching \(M\) in \(H\), we have \(\vec{i}_{\mathcal P}(V(M))=\sum_{e\in M}\vec{i}_{\mathcal P}(e)\in L\).
Since \(\vec{i}_{\mathcal P}(V)\notin L\), \(H\) contains no perfect matching.
\end{construction}

\subsection{The Nonpartite Case}\label{subsec:nonpartite}

We first recall the terminology needed to state the structural result of Keevash and Mycroft.
An \(m\)-vector is a vector with nonnegative integer coordinates whose sum is \(m\).
For an \(n\)-vertex \(k\)-graph \(H\), a partition \(\mathcal P\) of \(V(H)\), and \(\mu>0\), let \(I_{\mathcal P}^{\mu}(H)\) be the set of all \(k\)-vectors \(\vec v\) for which at least \(\mu n^k\) edges \(e\in H\) satisfy \(\vec i_{\mathcal P}(e)=\vec v\).
The \(\mu\)-\textit{robust edge-lattice} \(L_{\mathcal P}^{\mu}(H)\) is the lattice generated by \(I_{\mathcal P}^{\mu}(H)\). 
Let \(L_{\max}^d\) be the lattice generated by all \(k\)-vectors in \(\mathbb Z^d\), so \(L_{\max}^d=\{\vec v\in\mathbb Z^d:k\mid\sum_{i=1}^d\vec v|_i\}\).
A lattice \(L\subseteq L_{\max}^d\) is \textit{complete} if \(L=L_{\max}^d\), and \textit{incomplete} otherwise.
Writing \(\vec u_i\) for the \(i\)-th unit vector, a \textit{transferral} is a vector \(\vec u_i-\vec u_j\) with \(i\ne j\).
A lattice is \textit{transferral-free} if it contains no transferral.

The following theorem is due to Keevash and Mycroft~\cite[Theorem~2.9]{keevash2015geometric}; we use the formulation of the space-barrier condition given by Han~\cite[Theorem~2.3]{han2021perfect}. 
Throughout this paper, we write $a\ll b$ to mean that $a$ is sufficiently small depending on $b$. 
Longer hierarchies are interpreted similarly, and all constants in such hierarchies are positive.

\begin{theorem}
\cite{keevash2015geometric,han2021perfect}
\label{thm:KM_complex}
Suppose \(1/n_0\ll\gamma\ll\mu,\sigma\ll1/k\).
Let \(J\) be a \(k\)-complex on \(n\ge n_0\) vertices with \(k\mid n\) satisfying
\[
\delta(J)\ge \left(n,\left(\frac{k-1}{k}-\gamma\right)n, \dots,\left(\frac1k-\gamma\right)n\right).
\]
Then \(J\) has at least one of the following properties:
\begin{enumerate}[label=(\roman*)]
    \item \textbf{Space barrier:} There exist \(p\in[k-1]\) and \(S\subseteq V(J)\) with \(|S|=\lfloor pn/k\rfloor\) such that \(e(J_{p+1}[S])\le\sigma n^{p+1}\).
    \item \textbf{Divisibility barrier:} There exists a partition \(\mathcal P\) of \(V(J)\) into \(d\le k\) parts of size at least \(\delta_{k-1}(J)-\mu n\) such that \(L_{\mathcal P}^{\mu}(J_k)\) is incomplete and transferral-free. 
    \item \textbf{Matching:} \(J_k\) contains a perfect matching.
\end{enumerate}
\end{theorem}

These alternatives need not be mutually exclusive: an incomplete robust edge-lattice does not by itself exclude a perfect matching.
Instead, we test whether a matching of bounded size can resolve the divisibility condition.
To obtain the required partition, we use the notion of reachability introduced by Lo and Markstr\"om~\cite{lo2015f}.
For an \(N\)-vertex \(k\)-graph \(H\), distinct vertices \(u,v\in V(H)\) are \((\beta,t)\)-\textit{reachable} if there are at least \(\beta N^{tk-1}\) sets \(S\subseteq V(H)\setminus\{u,v\}\) of size \(tk-1\) such that both \(H[S\cup\{u\}]\) and \(H[S\cup\{v\}]\) contain perfect matchings.
A set \(U\subseteq V(H)\) is \((\beta,t)\)-\textit{closed} if every pair of distinct vertices in \(U\) is \((\beta,t)\)-reachable in \(H\).

The following lemma is the nonpartite case of Lemma~\ref{lem:partition_PF}, whose proof is given in Section~\ref{sec:Preliminaries}.

\begin{lemma}\label{lem:PP_complex}
Let \(1/n_0\ll\beta\ll\gamma\ll1/k\), where \(k\ge3\).
Let \(J\) be a \(k\)-complex on \(n\ge n_0\) vertices satisfying
\begin{equation}\label{eq:deg_complex}
\delta(J)\ge \left(n,\left(\frac{k-1}{k}-\gamma\right)n, \dots,\left(\frac1k-\gamma\right)n\right).
\end{equation}
Then, in time \(O(n^{k2^k+1})\), we can find a partition \(\mathcal P=\{V_1,\ldots,V_d\}\) of \(V(J)\), with \(d\le k\), such that \(|V_i|\ge(1/k-2\gamma)n\) and \(V_i\) is \((\beta,2^k)\)-closed in \(J_k\) for every \(i\in[d]\). 
\end{lemma}

We adapt the notion of $q$-solubility from~\cite[Section~3.2]{han2020complexity}. 
Given a partition \(\mathcal P=\{V_1,\ldots,V_d\}\) of \(V(J)\) and a lattice \(L\subseteq L_{\max}^d\), a (possibly empty) matching \(M\) in \(J_k\) is a \textit{solution} for \((\mathcal P,L)\) if \(\vec i_{\mathcal P}(V(J)\setminus V(M))\in L\).
We say that \((\mathcal P,L)\) is \(q\)-\textit{soluble} if it has a solution of size at most \(q\). 

\begin{theorem}\label{thm:k_complex}
Let \(1/n_0\ll\beta,\mu\ll\gamma\ll1/k,\sigma\), where \(k\ge3\).
Let \(J\) be a \(k\)-complex on \(n\ge n_0\) vertices with \(k\mid n\) satisfying \eqref{eq:deg_complex}, and let \(\mathcal P\) be a partition obtained from Lemma~\ref{lem:PP_complex}.
Then \(J\) has at least one of the following properties:
\begin{enumerate}[label=(\roman*)]
    \item \textbf{Space barrier:} There exist \(p\in[k-1]\) and \(S\subseteq V(J)\) with \(|S|=\lfloor pn/k\rfloor\) such that \(e(J_{p+1}[S])\le\sigma n^{p+1}\).\label{item:space_barrier}
    \item \(J_k\) contains a perfect matching if and only if \((\mathcal P,L_{\mathcal P}^{\mu}(J_k))\) is \(k^{k-1}\)-soluble.\label{item:two_version}
\end{enumerate}
\end{theorem}

When the space barrier condition in \ref{item:space_barrier} does not hold, Theorem~\ref{thm:k_complex} reduces the existence of a perfect matching to checking matchings of size bounded only in terms of \(k\).
Under a slightly stronger degree sequence condition, space barriers are automatically excluded, yielding the following algorithmic consequence.

\begin{corollary}\label{cor:algorithm_complex}
Fix \(k\ge3\) and \(\gamma>0\).
Let \(J\) be an \(n\)-vertex \(k\)-complex with 
\[\delta(J)\ge \left(n,\left(\frac{k-1}{k}+\gamma\right)n, \dots,\left(\frac1k+
\gamma\right)n\right).\]
Then there exists an algorithm with running time \(O(n^{k^k})\) which determines whether \(J_k\) contains a perfect matching.
\end{corollary}

\begin{proof}
Choose \(1/n_0\ll\beta,\mu\ll\gamma'\ll\sigma\ll\gamma,1/k\).
Since \(n_0\) is fixed, the case \(n\le n_0\) can be handled by brute force.
If \(k\nmid n\), then \(J_k\) contains no perfect matching.
Thus we may assume that \(n>n_0\) and \(k\mid n\).
For every \(p\in[k-1]\) and \(S\subseteq V(J)\) with \(|S|=pn/k\), each \(j\)-edge \(e\in J_j[S]\), where \(j\in[p]\), satisfies \(\deg_{J[S]}(e)\ge\delta_j(J)-(n-|S|)\ge((p-j)/k+\gamma)n\ge\gamma n\).
Since every vertex of \(S\) is a \(1\)-edge, counting successive extensions gives \(e(J_{p+1}[S])\ge |S|(\gamma n)^p/(p+1)!>\sigma n^{p+1}\).
Hence \ref{item:space_barrier} of Theorem~\ref{thm:k_complex} does not hold.

Applying Lemma~\ref{lem:PP_complex} with \(\gamma'\) in place of \(\gamma\), we find \(\mathcal P\) in time \(O(n^{k2^k+1})\), and compute \(L_{\mathcal P}^{\mu}(J_k)\) in time \(O(n^k)\).
By Theorem~\ref{thm:k_complex}, also applied with \(\gamma'\) in place of \(\gamma\), it suffices to check whether \((\mathcal P,L_{\mathcal P}^{\mu}(J_k))\) is \(k^{k-1}\)-soluble.
We enumerate all matchings \(M\) of size at most \(k^{k-1}\) and check whether \(\vec i_{\mathcal P}(V(J)\setminus V(M))\in L_{\mathcal P}^{\mu}(J_k)\), which takes time \(O(n^{k^k})\).
Since \(k2^k+1\le k^k\) for \(k\ge3\), the overall running time is \(O(n^{k^k})\).
\end{proof}

\subsection{The Partite Case}\label{subsec:partite_complexes}

We next consider a partite version of these results.
Let \(\mathcal P=\{V_1,\ldots,V_r\}\) partition a vertex set \(V\), where \(r\ge k\).
A set \(S\subseteq V\) is \(\mathcal P\)-\textit{partite} if \(|S\cap V_i|\le1\) for every \(i\in[r]\), and a hypergraph is \(\mathcal P\)-partite if all of its edges are \(\mathcal P\)-partite.
Accordingly, a \(k\)-vector in \(\mathbb Z^r\) is \(\mathcal P\)-partite if each of its coordinates is either \(0\) or \(1\).
For a \(\mathcal P\)-partite \(k\)-system \(J\) and \(0\le j<k\), define
\[
\delta_j^*(J):=\min_{e\in J_j}\min_{\substack{i\in[r]\\e\cap V_i=\emptyset}}|\{v\in V_i:e\cup\{v\}\in J_{j+1}\}|.
\]
Thus \(\delta_j^*(J)\) is the minimum number of extensions of a \(j\)-edge into any part that it does not meet.
The \textit{partite degree sequence} is \(\delta^*(J):=(\delta_0^*(J),\ldots,\delta_{k-1}^*(J))\).

For a matching \(M\) in a \(\mathcal P\)-partite \(k\)-graph and a \(\mathcal P\)-partite \(k\)-vector \(\vec v\), let \(N_{\vec v}(M)\) be the number of edges \(e\in M\) with \(\vec i_{\mathcal P}(e)=\vec v\).
For \(0\le\alpha<1\), we say that \(M\) is \(\alpha\)-\textit{balanced} if \(N_{\vec v'}(M)\ge(1-\alpha)N_{\vec v}(M)\) for every two \(\mathcal P\)-partite \(k\)-vectors \(\vec v,\vec v'\).
When \(\alpha=0\), we say that \(M\) is \textit{balanced}.

A partition \(\mathcal P'=\{W_1,\ldots,W_d\}\) \textit{refines} \(\mathcal P\) if every \(W_h\) is contained in a part of \(\mathcal P\).
For such a refinement, a lattice \(L\subseteq\mathbb Z^d\) is \textit{complete with respect to \(\mathcal P\)} if it contains every transferral \(\vec u_h-\vec u_{h'}\) for which \(W_h\) and \(W_{h'}\) lie in the same part of \(\mathcal P\), and \textit{incomplete with respect to \(\mathcal P\)} otherwise.
It is \textit{transferral-free with respect to \(\mathcal P\)} if it contains none of these transferrals.
In the partite setting, \(n\) denotes the common size of the original parts, and the threshold defining \(I_{\mathcal P'}^{\mu}(J_k)\) is \(\mu n^k\).
Reachability and closedness are defined in the ambient hypergraph \(J_k\), which has \(rn\) vertices.

Keevash and Mycroft~\cite[Theorem~2.10]{keevash2015geometric} proved the following partite analogue of Theorem~\ref{thm:KM_complex}.
We again use the formulation of the space-barrier condition given by Han~\cite[Theorem~2.4]{han2021perfect}.

\begin{theorem}\cite{keevash2015geometric,han2021perfect}
\label{thm:KM_P_partite}
Suppose \(1/n_0\ll\alpha,\gamma\ll\mu,\sigma\ll1/r\le1/k\), where \(r\ge k\ge3\).
Let \(\mathcal P=\{V_1,\ldots,V_r\}\) partition \(V\) into parts of size \(n\ge n_0\), where \(k\mid rn\).
Let \(J\) be a \(\mathcal P\)-partite \(k\)-complex satisfying
\begin{equation}\label{eq:partite_degree_sequence}
\delta^*(J)\ge\left(n,\left(\frac{k-1}{k}-\gamma\right)n,\ldots,\left(\frac1k-\gamma\right)n\right).
\end{equation}
Then \(J\) has at least one of the following properties:
\begin{enumerate}[label=(\roman*)]
    \item \textbf{Space barrier:} There exist \(p\in[k-1]\) and sets \(S_i\subseteq V_i\), with \(|S_i|=\lfloor pn/k\rfloor\) for all \(i\in[r]\), such that \(e(J_{p+1}[S])\le\sigma n^{p+1}\), where \(S:=\bigcup_{i=1}^rS_i\).
    \item \textbf{Divisibility barrier:} There exists a partition \(\mathcal P'\) refining \(\mathcal P\) into \(d\le kr\) parts, each of size at least \(\delta_{k-1}^*(J)-\mu n\), such that \(L_{\mathcal P'}^{\mu}(J_k)\) is incomplete and transferral-free with respect to \(\mathcal P\).
    \item \textbf{Matching:} \(J_k\) contains an \(\alpha\)-balanced perfect matching.
\end{enumerate}
\end{theorem}

Our result also extends to this setting while retaining the approximate balance of the perfect matching.
The required refinement can be found as part of the following result.

\begin{theorem}\label{thm:P_partite}
Suppose \(1/n_0\ll\alpha,\beta,\mu\ll\gamma\ll\sigma,1/r,1/k\), where \(r\ge k\ge3\).
Let \(\mathcal P=\{V_1,\ldots,V_r\}\) partition \(V\) into parts of size \(n\ge n_0\), where \(k\mid rn\).
Let \(J\) be a \(\mathcal P\)-partite \(k\)-complex satisfying \eqref{eq:partite_degree_sequence}.
In time \(O(n^{k2^k+1})\), we can find a partition \(\mathcal P'=\{W_1,\ldots,W_d\}\) refining \(\mathcal P\), with \(d\le kr\), such that \(|W_h|\ge(1/k-2\gamma)n\) and \(W_h\) is \((\beta,2^k)\)-closed in \(J_k\) for every \(h\in[d]\).
For this partition, \(J\) has at least one of the following properties:
\begin{enumerate}[label=(\roman*)]
    \item \textbf{Space barrier:} There exist \(p\in[k-1]\) and sets \(S_i\subseteq V_i\), with \(|S_i|=\lfloor pn/k\rfloor\) for all \(i\in[r]\), such that \(e(J_{p+1}[S])\le\sigma n^{p+1}\), where \(S:=\bigcup_{i=1}^rS_i\).\label{item:space_barrier_P}
    \item \(J_k\) contains an \(\alpha\)-balanced perfect matching if and only if \((\mathcal P',L_{\mathcal P'}^{\mu}(J_k))\) is \(k^{r(k-1)}\)-soluble.\label{item:solubility_P}
\end{enumerate}
\end{theorem}

Theorems~\ref{thm:k_complex} and~\ref{thm:P_partite} will follow from the general result in the next section.

\section{Allocations and the General Theorem}\label{sec:general_theorem}

\subsection{Allocations and Structural Results}

The allocation framework of Keevash and Mycroft~\cite{keevash2015geometric} provides a common extension of the two settings in Section~\ref{sec:main_results}. 
It allows us to specify the permitted edge types and the proportions in which they should occur in a perfect matching.
Let \(k,r\ge1\) be integers.
An allocation function is a function \(f:[k]\to[r]\), whose index vector is defined by
\(\vec{i}(f):=(|f^{-1}(1)|,\ldots,|f^{-1}(r)|)\in\mathbb Z^r\).

An allocation \(F\) is a multiset of allocation functions obtained as follows.
Given a nonempty multiset \(I\) of \(k\)-vectors in \(\mathbb Z^r\), for each \(\vec v\in I\), choose an allocation function \(f\) with \(\vec{i}(f)=\vec v\), and include all \(k!\) permutations of \(f\) in \(F\), counting multiplicities.
We write \(I(F)\) for the multiset of \(k\)-vectors from which \(F\) is obtained. 
An allocation \(F\) is called \((k,r)\)-\textit{uniform} if, for every \(j\in[k]\) and \(i\in[r]\), exactly \(|F|/r\) members \(f\in F\) satisfy \(f(j)=i\).
We say that \(F\) is \textit{connected} if there exists a connected graph \(G_F\) on \([r]\) such that, for every \(ii'\in E(G_F)\) and distinct \(j,j'\in[k]\), some \(f\in F\) satisfies \(f(j)=i\) and \(f(j')=i'\).

Let \(\mathcal P=\{V_1,\ldots,V_r\}\) be a partition of a vertex set \(V\).
A \(k\)-system \(J\) on \(V\) is called \(\mathcal PF\)-\textit{partite} if, for every \(j\in[k]\) and \(e\in J_j\), there exist \(f\in F\) and an ordering \(e=\{v_1,\ldots,v_j\}\) such that \(v_i\in V_{f(i)}\) for all \(i\in[j]\). 
For \(f\in F\) and \(0\le j<k\), let \(\delta_j^f(J)\) be the minimum, over all \(j\)-edges \(e=\{v_1,\ldots,v_j\}\) with \(v_i\in V_{f(i)}\) for \(i\in[j]\), of the number of vertices \(v_{j+1}\in V_{f(j+1)}\) such that \(e\cup\{v_{j+1}\}\in J_{j+1}\).
The minimum \(F\)-degree sequence of \(J\) is defined by
\[\delta^F(J):=(\delta_0^F(J),\ldots,\delta_{k-1}^F(J)),\]
where \(\delta_j^F(J):=\min_{f\in F}\delta_j^f(J)\). 
For \(r=1\), this is the ordinary degree sequence; when \(r\ge k\) and \(F\) consists of all injections from \([k]\) to \([r]\), it is the partite degree sequence \(\delta^*(J)\).

For a matching \(M\) in \(J_k\) and a distinct vector \(\vec v\) occurring in \(I(F)\), let \(m_{\vec v}\) denote its multiplicity and let \(N_{\vec v}(M)\) count the edges of \(M\) with index vector \(\vec v\) with respect to \(\mathcal P\).
For \(0\le\alpha<1\), we say that \(M\) \(\alpha\)-\textit{represents} \(F\) if \(N_{\vec v'}(M)/m_{\vec v'}\ge(1-\alpha)N_{\vec v}(M)/m_{\vec v}\) for all \(\vec v,\vec v'\in I(F)\).
When \(\alpha=0\), we say that \(M\) is \(F\)-\textit{balanced}.
Thus, for the allocation consisting of all injections, \(\alpha\)-representation is precisely \(\alpha\)-balancedness.
We retain the conventions from Section~\ref{subsec:partite_complexes}: robustness uses the common part size \(n\), whereas reachability uses the total number \(rn\) of vertices.

We use the following formulation of Keevash and Mycroft's theorem~\cite[Theorem~7.11]{keevash2015geometric}, with the space-barrier condition expressed in terms of $J_{p+1}$, as in Han~\cite[Theorem~3.1]{han2021perfect}.

\begin{theorem}
\cite{keevash2015geometric,han2021perfect}
\label{thm:KM_partite}
Suppose \(1/n_0\ll\alpha\ll\gamma\ll\sigma,\mu\ll1/D_F,1/r,1/k\).
Let \(F\) be a connected \((k,r)\)-uniform allocation with \(|F|\le D_F\).
Let \(\mathcal P=\{V_1,\ldots,V_r\}\) be a partition of a vertex set \(V\) with \(|V_i|=n\ge n_0\) for all \(i\in[r]\), where \(k|I(F)|\mid rn\).
Let \(J\) be a \(\mathcal PF\)-partite \(k\)-complex on \(V\) satisfying
\[
\delta^F(J)\ge
\left(n,\left(\frac{k-1}{k}-\gamma\right)n,
\ldots,\left(\frac1k-\gamma\right)n\right).
\]
Then \(J\) has at least one of the following properties:
\begin{enumerate}[label=(\roman*)]
    \item \textbf{Space barrier:} There exist \(p\in[k-1]\) and sets \(S_i\subseteq V_i\) with \(|S_i|=\lfloor pn/k\rfloor\) for all \(i\in[r]\) such that \(e(J_{p+1}[S])\le\sigma n^{p+1}\), where \(S:=\bigcup_{i=1}^rS_i\).
    \item \textbf{Divisibility barrier:} There exists a partition \(\mathcal P'\) refining \(\mathcal P\), with each part of size at least \(n/k-\mu n\), such that \(L_{\mathcal P'}^\mu(J_k)\) is incomplete with respect to \(\mathcal P\).
    \item \textbf{Matching:} \(J_k\) contains a perfect matching which \(\alpha\)-represents \(F\).
\end{enumerate}
\end{theorem}


\subsection{General Result}

To state our general result, we first need a refinement of \(\mathcal P\) into closed sets.
The following lemma is obtained from Han~\cite[Proposition~4.1]{han2021perfect} and the partition lemma of Han and Treglown~\cite[Lemma~6.3]{han2020complexity}.
We give the proof in Section~\ref{sec:Preliminaries}. 
Taking \(r=1\) and \(F\) to consist of the \(k!\) copies of the unique function from \([k]\) to \([1]\) gives Lemma~\ref{lem:PP_complex}.

\begin{lemma}\label{lem:partition_PF}
Let \(1/n_0\ll\beta\ll\gamma\ll1/k,1/r,1/D_F\), where \(k\ge3\) and \(r\ge1\) are integers.
Suppose that \(F\) is a connected \((k,r)\)-uniform allocation with \(|F|\le D_F\).
Let \(\mathcal P=\{V_1,\ldots,V_r\}\) be a partition of a vertex set \(V\) with \(|V_i|=n\ge n_0\) for all \(i\in[r]\).
Let \(J\) be a \(\mathcal PF\)-partite \(k\)-complex on \(V\) satisfying
\begin{equation}\label{eq:deg_PF}
\delta^F(J)\ge\left(n,\left(\frac{k-1}{k}-\gamma\right)n,\ldots,\left(\frac1k-\gamma\right)n\right). 
\end{equation}
Then, in time \(O(n^{2^k k+1})\), we can find a partition \(\mathcal P'=\{W_1,\ldots,W_d\}\) refining \(\mathcal P\), with \(d\le kr\), such that \(|W_h|\ge(1/k-2\gamma)n\) and \(W_h\) is \((\beta,2^k)\)-closed in \(J_k\) for every \(h\in[d]\).
\end{lemma}

The definition of a solution and of \(q\)-solubility is unchanged, now applied to the refinement \(\mathcal P'\).
Our general result is the following.

\begin{theorem}\label{thm:main_structural_thm}
Let \(1/n_0\ll\alpha,\beta,\mu\ll\gamma\ll\sigma,1/k,1/r,1/D_F\), where \(k\ge3\) and \(\sigma>0\).
Suppose that \(F\) is a connected \((k,r)\)-uniform allocation with \(|F|\le D_F\).
Let \(\mathcal P=\{V_1,\ldots,V_r\}\) be a partition of a vertex set \(V\) with \(|V_i|=n\ge n_0\) for all \(i\in[r]\), where \(k\mid rn\).
Let \(J\) be a \(\mathcal PF\)-partite \(k\)-complex satisfying \eqref{eq:deg_PF} and let \(\mathcal P'=\{W_1,\ldots,W_d\}\) be a partition obtained from Lemma~\ref{lem:partition_PF}. 
Then \(J\) has at least one of the following properties:
\begin{enumerate}[label=(\roman*)]
    \item \textbf{Space barrier:} There exist \(p\in[k-1]\) and sets \(S_i\subseteq V_i\) with \(|S_i|=\lfloor pn/k\rfloor\) for all \(i\in[r]\) such that \(e(J_{p+1}[S])\le\sigma n^{p+1}\), where \(S:=\bigcup_{i=1}^r S_i\).\label{item:space_barrier_PF}

    \item \(J_k\) contains a perfect matching which \(\alpha\)-represents \(F\) if and only if \((\mathcal P',L_{\mathcal P'}^\mu(J_k))\) is \(k^{d-r}\)-soluble.\label{item:solubility_PF}
\end{enumerate}
\end{theorem}

Our proof adapts the lattice-based absorbing approach introduced by Han~\cite{han2017decision} and developed further by Han and Treglown~\cite{han2020complexity} to the allocation setting.
A key step is to bound the number of cosets of the robust edge-lattice within the lattice generated by the allowed edge types, which gives the bound on the size of a solution.
After the preliminary lemmas in Section~\ref{sec:Preliminaries}, we introduce this relative coset group and establish the coset bound in Section~\ref{subsec:coset_bound}.
We then prove the general theorem and deduce the nonpartite and \(\mathcal P\)-partite results in Section~\ref{subsec:main_thm}.

\section{Preliminaries}\label{sec:Preliminaries}

We first prove the partition lemma from Section~\ref{sec:general_theorem}.
We then recall the almost-perfect-matching and absorbing lemmas.


\begin{proof}[Proof of Lemma~\ref{lem:partition_PF}]
Write \(H:=J_k\) and \(N:=rn\), and choose \(1/n_0\ll\beta\ll\alpha_1\ll\alpha_0\ll\gamma\).
For \(v\in V(H)\), let \(\widetilde N_{\alpha_0,1}(v,H)\) denote the set of vertices that are \((\alpha_0,1)\)-reachable to \(v\) in \(H\).
By~\cite[Proposition~4.1]{han2021perfect}, for every \(i\in[r]\) and \(v\in V_i\), we have
\[
|\widetilde N_{\alpha_0,1}(v,H)\cap V_i|\ge\delta_{k-1}^F(J)-\sqrt{\alpha_0}\,n\ge\left(\frac1k-\frac{3\gamma}{2}\right)n.
\]
In particular, every vertex has degree at least $\alpha_0N^{k-1}$ in $H$, so $e(H)\ge\alpha_0N^k/k$.
For any $(\alpha_0,1)$-reachable pair $x,y$, there are at least $\alpha_0N^{k-1}$ $(k-1)$-sets $S$ with $S\cup\{x\},S\cup\{y\}\in E(H)$.
For each such $S$, at least $e(H)-(k+1)N^{k-1}\ge\alpha_0N^k/(2k)$ edges $e$ are disjoint from $S\cup\{x,y\}$.
Since each union $S\cup e$ is counted at most $\binom{2k-1}{k-1}$ times, we obtain at least $\alpha_1N^{2k-1}$ distinct such sets, so $x,y$ are $(\alpha_1,2)$-reachable.
Consequently, every $v\in V_i$ has at least $(1/k-3\gamma/2)n$ vertices in $V_i$ that are $(\alpha_1,2)$-reachable to it.

Fix $i\in[r]$.
We next show that any $k+1$ vertices $x_1,\ldots,x_{k+1}\in V_i$ contain an $(\alpha_1,2)$-reachable pair. 
Set $A_j:=\widetilde N_{\alpha_0,1}(x_j,H)\cap V_i$ for $j\in[k+1]$. 
Since \(\bigcup_jA_j\subseteq V_i\), we have
\[
\sum_{1\le j<\ell\le k+1}|A_j\cap A_\ell|\ge\sum_{j=1}^{k+1}|A_j|-n\ge\left(\frac1k-\frac{3(k+1)\gamma}{2}\right)n\ge\frac{n}{2k}.
\]
Some pair \(x_j,x_\ell\) therefore has at least \(n/(2k\binom{k+1}{2})\) common \((\alpha_0,1)\)-reachable vertices in \(V_i\).
For each such vertex $v$, consider all ordered pairs of disjoint $(k-1)$-sets $S,T$ avoiding $x_j,x_\ell,v$ such that
$S\cup\{x_j\},S\cup\{v\},T\cup\{x_\ell\},T\cup\{v\}\in E(H)$.
Choosing $S$ first and then $T$, we have at least $\alpha_0N^{k-1}-(k+2)N^{k-2}\ge\alpha_0N^{k-1}/2$ choices at each step.
Adding either $x_j$ or $x_\ell$ to $S\cup T\cup\{v\}$ gives a set spanning a perfect matching.
Since each union is counted at most $(2k-1)\binom{2k-2}{k-1}$ times, we obtain at least $\alpha_1N^{2k-1}$ distinct such sets, so $x_j,x_\ell$ are $(\alpha_1,2)$-reachable.

Let $F_*$ consist of two disjoint $k$-edges.
Apply~\cite[Lemma~6.3]{han2020complexity} with $H=J_k$, $S=V_i$, $m=2k$, $c=k$, and $\delta'=(1/k-3\gamma/2)/r$.
Both hypotheses hold by the preceding arguments, since $(F_*,\alpha_1,1)$-reachability is precisely $(\alpha_1,2)$-reachability.
The lemma partitions $V_i$ into at most $k$ parts, each of size at least $(\delta'-\alpha_1)N\ge(1/k-2\gamma)n$ and each $(F_*,\beta,2^{k-1})$-closed, equivalently $(\beta,2^k)$-closed in $J_k$.
Applying this to all $r$ original parts gives the required refinement into at most $kr$ parts in total time $O(rN^{2^{k-1}(2k)+1})=O(n^{k2^k+1})$.
\end{proof}

The following result of Keevash and Mycroft~\cite[Lemma~7.6]{keevash2015geometric} provides an \(F\)-balanced matching covering almost every vertex when space barriers are excluded.

\begin{lemma}\label{lem:almost_PM_for_k-complex}
\cite{keevash2015geometric}
Suppose that $1/n_0\ll\xi\ll\gamma\ll\sigma,1/D_F,1/r,1/k$.
Let $F$ be a connected $(k,r)$-uniform allocation with $|F|\le D_F$.
Let $\mathcal P=\{V_1,\ldots,V_r\}$ be a partition of a vertex set $V$ with $|V_i|=n\ge n_0$ for all $i\in[r]$.
Let $J$ be a $\mathcal PF$-partite $k$-system on $V$ satisfying
\[
\delta^F(J)\ge\left(n,\left(\frac{k-1}{k}-\gamma\right)n,\ldots,\left(\frac1k-\gamma\right)n\right).
\]
Suppose moreover that, for every $p\in[k-1]$ and sets $S_i\subseteq V_i$ with $|S_i|=\lfloor pn/k\rfloor$ for all $i\in[r]$, we have $e(J_{p+1}[S])\ge\sigma n^{p+1}$, where $S:=\bigcup_{i=1}^rS_i$.
Then $J_k$ contains an $F$-balanced matching $M$ which covers all but at most $\xi n$ vertices of $V$.
\end{lemma}

To cover the remaining vertices, we use absorbing sets.
For a \(k\)-set \(S\subseteq V(H)\), a set \(T\subseteq V(H)\setminus S\) is an \textit{absorbing \(i\)-set} for \(S\) if \(|T|=i\) and both \(H[T]\) and \(H[T\cup S]\) contain perfect matchings.
We use the quantitative version of the absorbing lemma from~\cite[Lemma~3.4]{han2017decision} given in~\cite[Lemma~4.3]{han2021perfect}. 
In the formulation below, we may assume that each member of the absorbing family induces a subgraph containing a perfect matching, since any member failing this condition cannot absorb any \(k\)-set and may be discarded.

\begin{lemma}\cite{han2021perfect}\label{lem:absorbing_lemma}
    Suppose \(1/n \ll \phi \ll \beta, \mu \ll 1/k, 1/d,1/t\) and \(H\) is a \(k\)-graph on \(n\) vertices. 
    Suppose \(\mathcal{P} = \{V_1, \dots, V_d\}\) is a partition of \(V(H)\) such that for each \(i \in [d]\), \(V_i\) is \((\beta, t)\)-closed.
    Then there is a family \(\mathcal{F}_{\text{abs}}\) of disjoint \(tk^2\)-sets with size at most \(\beta n\) such that \(H[F]\) contains a perfect matching for every \(F\in\mathcal F_{\mathrm{abs}}\), and every \(k\)-vertex set \(S\) with \(\vec{i}_{\mathcal{P}}(S) \in {I}_{\mathcal{P}}^{\mu}(H)\) has at least \(\phi n\) absorbing \(tk^2\)-sets in \(\mathcal{F}_{\text{abs}}\).
\end{lemma}

\section{Proofs}

\subsection{The Coset Group Bound}\label{subsec:coset_bound}

We first specify the lattice determined by the allowed allocation types.
Let \(F\) be a \((k,r)\)-uniform allocation, and let \(\mathcal P=\{V_1,\ldots,V_r\}\) and \(\mathcal P'=\{W_1,\ldots,W_d\}\) be partitions such that \(\mathcal P'\) refines \(\mathcal P\).
For \(\vec v\in\mathbb Z^d\), define \(\pi_{\mathcal P}(\vec v)\in\mathbb Z^r\) by \(\pi_{\mathcal P}(\vec v)|_i:=\sum_{W_h\subseteq V_i}\vec v|_h\) for every \(i\in[r]\).
A \(k\)-vector \(\vec v\in\mathbb Z^d\) is \(F\)-\textit{admissible} if \(\pi_{\mathcal P}(\vec v)\in I(F)\).
Let \(I_{\mathcal P'}^F\) be the set of all \(F\)-admissible \(k\)-vectors, and let \(L_{\mathcal P'}^F\) be the lattice they generate.
For a \(\mathcal PF\)-partite \(k\)-system \(J\), every edge of \(J_k\) has an \(F\)-admissible index vector, so \(I_{\mathcal P'}^{\mu}(J_k)\subseteq I_{\mathcal P'}^F\) and \(L_{\mathcal P'}^{\mu}(J_k)\subseteq L_{\mathcal P'}^F\).

Since \(L_{\mathcal P'}^F\) need not have full rank, the usual
coset group \(L_{\max}^d/L\) defined in
\cite[Definition~6.3]{keevash2013polynomial} may be infinite
even when \(L=L_{\mathcal P'}^F\).
We therefore define the \textit{relative coset group} of a lattice
\(L\subseteq L_{\mathcal P'}^F\) by
\(Q_F(\mathcal P',L):=L_{\mathcal P'}^F/L\).

The following proposition bounds its order whenever the space-barrier condition is excluded.
It applies to \(k\)-systems and does not require the closedness properties of the refinement used in the main theorem. 
\begin{proposition}\label{pro:coset_group_PF}
Suppose $1/n_0\ll\mu\ll\gamma\ll\sigma,\eta,1/D_F,1/r,1/d,1/k$, where $k\ge3$ and $d\ge r$.
Let $F$ be a connected $(k,r)$-uniform allocation with $|F|\le D_F$.
Let $\mathcal P=\{V_1,\ldots,V_r\}$ be a partition of a vertex set $V$ with $|V_i|=n\ge n_0$ for all $i\in[r]$.
Let $J$ be a $\mathcal PF$-partite $k$-system on $V$ satisfying
\begin{equation}\label{eq:F_degree_coset}
    \delta^F(J)\ge
    \left(n,\left(\frac{k-1}{k}-\gamma\right)n,
    \ldots,\left(\frac1k-\gamma\right)n\right).
\end{equation}
Let \(\mathcal P'=\{W_1,\ldots,W_d\}\) refine \(\mathcal P\), with \(|W_h|\ge\eta n\) for every \(h\in[d]\).
Suppose that, for every \(p\in[k-1]\) and sets \(S_i\subseteq V_i\) with \(|S_i|=\lfloor pn/k\rfloor\) for all \(i\in[r]\), we have \(e(J_{p+1}[S])\ge\sigma n^{p+1}\), where \(S:=\bigcup_{i=1}^rS_i\).
Then \(|Q_F(\mathcal P',L_{\mathcal P'}^{\mu}(J_k))|\le k^{d-r}\).
\end{proposition}

\begin{proof}
Write $I:=I_{\mathcal P'}^\mu(J_k)$ and $L:=L_{\mathcal P'}^\mu(J_k)$.
We say that an edge $e\in J_k$ is \emph{robust} if $\vec i_{\mathcal P'}(e)\in I$. 
Since $|W_h|\ge\eta n$ for every $h\in[d]$, we have $d\le r/\eta$. 
Thus, by the choice of $\mu$, there are at most $\binom{k+d-1}{k}\mu n^k<(\gamma n)^k/k!$ nonrobust edges in $J_k$.  
For each $f\in F$, counting successive extensions along $f$ using \eqref{eq:F_degree_coset} gives at least $(\gamma n)^k/k!$ distinct edges $e\in J_k$ with $\vec i_{\mathcal P}(e)=\vec i(f)$, at least one of which must be robust. 
Hence $\pi_{\mathcal P}(L)=\pi_{\mathcal P}(L_{\mathcal P'}^F)$.

Let $K:=\{\vec x\in\mathbb Z^d:\pi_{\mathcal P}(\vec x)=\vec 0\}$.
It follows that for every $\vec x\in L_{\mathcal P'}^F$ there exists $\vec y\in L$ such that $\vec x-\vec y\in K$.
Thus $L_{\mathcal P'}^F\subseteq L+K$, giving
\begin{equation}\label{eq:coset_kernel_PF}
    |Q_F(\mathcal P',L)|\le |(L+K)/L|=|K/(K\cap L)|.
\end{equation}
To bound $|K/(K\cap L)|$, let $\mathcal D$ be the set of all differences $\vec v-\vec v'$ with $\vec v,\vec v'\in I$ and $\pi_{\mathcal P}(\vec v)=\pi_{\mathcal P}(\vec v')$.
Then $\mathcal D\subseteq K\cap L$, and each vector in $\mathcal D$ is a sum of at most $k$ transferrals in $K$.
Indeed, since $\pi_{\mathcal P}(\vec v)=\pi_{\mathcal P}(\vec v')$, we may write $\vec v=\sum_{j=1}^k\vec u_{h_j}$ and $\vec v'=\sum_{j=1}^k\vec u_{h'_j}$ so that $W_{h_j}$ and $W_{h'_j}$ lie in the same part of $\mathcal P$ for every $j\in[k]$.
Each nonzero $\vec u_{h_j}-\vec u_{h'_j}$ is a transferral in $K$.

\begin{claim}\label{claim:coset_span_PF}
We have $\operatorname{span}_{\mathbb R}\mathcal D=\operatorname{span}_{\mathbb R}K$.
\end{claim}

\begin{proof}
Our argument is similar to those of Keevash and Mycroft~\cite[proofs of Lemmas~5.1 and~7.2]{keevash2015geometric}.
Suppose for a contradiction that \(\operatorname{span}_{\mathbb R}\mathcal D\) is a proper subspace of \(\operatorname{span}_{\mathbb R}K\). 
Then there exists a nonzero vector \(\mathbf a\in\operatorname{span}_{\mathbb R}K\) orthogonal to every vector in \(\mathcal D\). 
As \(\mathbf a\in\operatorname{span}_{\mathbb R}K\), for each \(i\in[r]\), the coordinates of \(\mathbf a\) indexed by the cells in \(V_i\) sum to zero. 
Hence, for some \(\ell\in[r]\), these coordinates are not all equal within \(V_\ell\).

For $v\in W_s$ and $e\in J_k$, we define a weight function $w$ by $w(v):=\vec a|_s$ and set $w(e):=\sum_{v\in e}w(v)=\vec a\cdot\vec i_{\mathcal P'}(e)$.
Since $w$ is not constant on $V_\ell$, we may assume that its maximum on $V_\ell$ is attained at most $n/2$ times -- we may replace $\vec a$ by $-\vec a$ if necessary. 
For any two robust edges $e,e'$ with $\vec i_{\mathcal P}(e)=\vec i_{\mathcal P}(e')$, we have $\vec i_{\mathcal P'}(e)-\vec i_{\mathcal P'}(e')\in\mathcal D$, and hence $w(e)=w(e')$.
For each $f\in F$, let $R_f$ denote the common weight of the robust edges $e$ with $\vec i_{\mathcal P}(e)=\vec i(f)$. 
In particular, $R_f=R_g$ whenever $\vec i(f)=\vec i(g)$.

For each $i\in[r]$, order the vertices of $V_i$ as $x_1^i,\ldots,x_n^i$ such that $w(x_1^i)\le\cdots\le w(x_n^i)$. 
For $j\in[k]$, let $t_j:=\lfloor(j/k-2\gamma)n\rfloor$ and $a_j^i:=w(x_{t_j}^i)$.
We first show that for every $f\in F$,
\begin{equation}\label{eq:coset_weight_PF}
    R_f=\sum_{j=1}^k a_j^{f(j)}.
\end{equation}
Indeed, fix $f\in F$ and greedily choose $v_1,\ldots,v_k$ along $f$, taking $v_j$ among the first $t_j$ vertices of $V_{f(j)}$ for each $j\in[k]$.
By \eqref{eq:F_degree_coset}, there are at least $\delta_{j-1}^F(J)-(n-t_j)\ge(1/k-3\gamma)n-1\ge\gamma n$ choices for $v_j$ at each step.
Since each edge is counted at most $k!$ times, we obtain at least $(\gamma n)^k/k!$ distinct $k$-edges, one of which must be robust.
Thus $R_f\le\sum_{j=1}^k a_j^{f(j)}$.
Conversely, choose $v_k,\ldots,v_1$ in this order, taking $v_j$ at position $t_j$ or later in $V_{f(j)}$.
Since the reverse of $f$ also belongs to $F$, there are at least $\delta_{k-j}^F(J)-(t_j-1)\ge\gamma n$ choices for $v_j$ at each step.
Again we obtain a robust edge, so $R_f\ge\sum_{j=1}^k a_j^{f(j)}$, proving~\eqref{eq:coset_weight_PF}.

Recall that at most $n/2$ vertices of $V_\ell$ attain the maximum weight in $V_\ell$.
Since $w$ is constant on each $W_s$, at least $\eta n$ vertices attain this maximum.
As \(n-t_k<\eta n\) and \(t_1<n/2\), \(x_{t_k}^\ell\) attains this maximum and \(x_{t_1}^\ell\) does not.
Thus \(a_1^\ell<a_k^\ell\), so there exists \(p\in [k-1]\) such that \(a_1^\ell=\cdots=a_p^\ell<a_{p+1}^\ell\). 
To see that the same holds in every part, fix \(j\in[p]\).
For each edge \(ii'\) of \(G_F\), choose \(f\in F\) with \(f(j)=i\) and \(f(j+1)=i'\).
Interchanging the values of \(f\) at \(j\) and \(j+1\) gives another member \(g\) of \(F\).
Since \(\vec i(f)=\vec i(g)\), we have \(R_f=R_g\), so cancelling the common terms in \eqref{eq:coset_weight_PF} gives \(a_{j+1}^i-a_j^i=a_{j+1}^{i'}-a_j^{i'}\).
Since \(G_F\) is connected, applying this equality along a path from \(\ell\) to \(i\) gives \(a_{j+1}^i-a_j^i=a_{j+1}^\ell-a_j^\ell\) for every \(i\in[r]\).
The right-hand side is zero for \(j<p\) and positive for \(j=p\), so \(a_1^i=\cdots=a_p^i<a_{p+1}^i\) for every \(i\in[r]\).

We now use the assumption on $J_{p+1}$ to construct a robust edge whose weight is strictly less than the value in \eqref{eq:coset_weight_PF} for its type. 
For each $i\in[r]$, let $S_i$ consist of the first $t_p$ vertices of $V_i$ and put $S:=\bigcup_{i=1}^r S_i$. Enlarging each $S_i$ to size $\lfloor pn/k\rfloor$ adds at most $2\gamma n+1$ vertices per part. 
Applying the assumption to the enlarged sets and discarding the edges meeting any added vertex, we obtain 
\[
    e(J_{p+1}[S])\ge\sigma n^{p+1}-r(2\gamma n+1)(rn)^p
    \ge\frac{\sigma}{2}n^{p+1}.
\]
Since $J$ is $\mathcal PF$-partite, for each such edge we may fix an ordering $v_1,\ldots,v_{p+1}$ and a function $f\in F$ with $v_j\in V_{f(j)}$ for every $j\in[p+1]$.
We extend each of these edges greedily along the corresponding $f$ as before, with at least $\gamma n$ choices for $v_j$ of weight at most $a_j^{f(j)}$ at each stage $j=p+2,\ldots,k$.
Since each $k$-edge is counted at most $k!$ times, we obtain at least $\sigma n^{p+1}(\gamma n)^{k-p-1}/(2k!)\ge(\gamma n)^k/k!$ distinct $k$-edges.
Choose a robust edge $e$ among them and let $f$ be the function used to construct it.
Then $\vec i_{\mathcal P}(e)=\vec i(f)$, so by the choice of $p$ and \eqref{eq:coset_weight_PF},
\[
    R_f=w(e)\le\sum_{j=1}^{p+1}a_p^{f(j)}+\sum_{j=p+2}^k a_j^{f(j)}
    <\sum_{j=1}^k a_j^{f(j)}=R_f,
\]
a contradiction.
\end{proof}

It remains to bound $|K/(K\cap L)|$.
Write $m:=d-r$.
If $m=0$, then $K=\{\vec 0\}$ and we are done.
Let $\operatorname{pr}:K\to\mathbb Z^m$ be the projection obtained by omitting one coordinate in each $V_i$.
This map is an isomorphism since each omitted coordinate is the negative sum of the remaining coordinates corresponding to the same $V_i$.
Since $K$ has rank $m$, Claim~\ref{claim:coset_span_PF} allows us to choose $m$ linearly independent vectors $\vec v_1,\ldots,\vec v_m\in\mathcal D$.
Let $A$ be the $m\times m$ matrix with columns $\operatorname{pr}(\vec v_1),\ldots,\operatorname{pr}(\vec v_m)$. 
Since $\operatorname{pr}(K\cap L)$ is a lattice containing all columns of $A$, we have $A\mathbb Z^m\subseteq\operatorname{pr}(K\cap L)$.
As $\operatorname{pr}$ is an isomorphism, we obtain
\[
|K/(K\cap L)|=|\mathbb Z^m/\operatorname{pr}(K\cap L)|\le|\mathbb Z^m/A\mathbb Z^m|=|\det A|.
\]

Recall that each \(\vec v_j\) is a sum of at most \(k\) transferrals in \(K\).
By multilinearity in the columns, \(\det A\) is a sum of at most \(k^m\) determinants of matrices whose columns are projections of transferrals in \(K\).
Each such column has at most one \(1\) and at most one \(-1\), with all other entries zero.

We show by induction on \(m\) that any \(m\times m\) matrix \(B\) satisfying this condition has determinant \(0\) or \(\pm1\).
The case \(m=1\) is immediate.
If \(B\) has a zero column, then \(\det B=0\).
If some column has exactly one nonzero entry, expanding along this column gives \(\det B=\pm\det B'\), where \(B'\) is an \((m-1)\times(m-1)\) submatrix satisfying the same condition.
The assertion then follows from the induction hypothesis.
In the remaining case, every column contains exactly one \(1\) and one \(-1\).
Thus the sum of all rows of \(B\) is the zero vector, so \(\det B=0\).
Applying the triangle inequality to the expansion of \(\det A\) and using \eqref{eq:coset_kernel_PF}, we obtain
\[
|Q_F(\mathcal P',L)|\le |K/(K\cap L)|\le|\det A|\le k^m=k^{d-r}.\qedhere
\]
\end{proof}

\subsection{Proof of the Main Theorem}\label{subsec:main_thm}

Let \(J\), \(\mathcal P\), and \(\mathcal P'\) satisfy the assumptions of Theorem~\ref{thm:main_structural_thm}.
If \ref{item:space_barrier_PF} holds, there is nothing to prove.
We may therefore assume that \(e(J_{p+1}[S])>\sigma n^{p+1}\) for every \(p\in[k-1]\) and every \(S=\bigcup_{i=1}^rS_i\) with \(S_i\subseteq V_i\) and \(|S_i|=\lfloor pn/k\rfloor\).
Write \(I:=I_{\mathcal P'}^{\mu}(J_k)\), \(L:=L_{\mathcal P'}^{\mu}(J_k)\), and \(Q:=Q_F(\mathcal P',L)\).
By Lemma~\ref{lem:partition_PF}, we have \(d\le kr\) and \(|W_h|\ge(1/k-2\gamma)n\ge n/(2k)\) for every \(h\in[d]\).
Applying Proposition~\ref{pro:coset_group_PF} with \(\eta=1/(2k)\), we obtain \(q:=|Q|\le k^{d-r}\le k^{r(k-1)}\).
We prove the two implications in \ref{item:solubility_PF} separately. 
\begin{proof}[Proof of the forward implication]
Let $M$ be any perfect matching in $J_k$. 
Choose a submatching $M'\subseteq M$ of minimum size such that $\vec i_{\mathcal P'}(V\setminus V(M'))\in L$. 
Suppose for a contradiction that $|M'|\ge q$.
Choose $q$ edges $e_1,\ldots,e_q$ of $M'$ and consider the $q+1$ partial sums $\sum_{i=1}^j\vec i_{\mathcal P'}(e_i)+L$ in $Q$, where $0\le j\le q$.
Two of these sums are equal, so some nonempty consecutive collection of these edges has total index vector in $L$.
Removing this collection from $M'$ gives a smaller submatching whose uncovered vertices still have index vector in $L$, contradicting the choice of $M'$.
Therefore, $|M'|\le q-1\le k^{d-r}$, proving that $(\mathcal P',L)$ is $k^{d-r}$-soluble.
\end{proof}


For the backward implication, we first observe that there is a constant $C=C(k,r)$ such that every $\vec w\in L$ admits a representation
\[
    \vec w=\sum_{\vec v\in I}a_{\vec v}\vec v,
    \qquad a_{\vec v}\in\mathbb Z,\quad
    |a_{\vec v}|\le C\|\vec w\|_1
    \quad\text{for all }\vec v\in I.
\]
Indeed, choose a $\mathbb Z$-basis $\vec b_1,\ldots,\vec b_\ell$ of $L$ and write $\vec w=\sum_{j=1}^\ell x_j\vec b_j$ with $x_j\in\mathbb Z$.
Applying Cramer's rule to $\ell$ linearly independent rows of the matrix with columns $\vec b_1,\ldots,\vec b_\ell$, we obtain $|x_j|\le C_0\|\vec w\|_1$ for every $j\in[\ell]$, where $C_0$ depends only on the chosen basis.
Expressing each $\vec b_j$ as a fixed integer linear combination of the vectors in $I$ gives the desired bound for fixed $d$ and $I$.
Since $d\le kr$ and $I$ consists of $k$-vectors in $\mathbb Z^d$, there are only finitely many choices of $d$ and $I$, so we may choose $C$ to depend only on $k$ and $r$.

\begin{proof}[Proof of the backward implication]
Choose constants such that
\[
1/n_0\ll\xi\ll\phi\ll\beta'\ll\alpha,\beta,\mu\ll\gamma\ll\sigma,1/k,1/r,1/D_F.
\]
Set $t:=2^{k}$. 
Suppose that $(\mathcal P',L)$ is $k^{d-r}$-soluble.
Then there exists a matching $M_1$ in $J_k$ such that $|M_1|\le k^{d-r}$ and $\vec i_{\mathcal P'}(V\setminus V(M_1))\in L$.

We first construct the absorbing matching.
Apply Lemma~\ref{lem:absorbing_lemma} to $J_k$, which has $rn$ vertices, with $\phi/r$, $\beta'/r$, and $\mu/r^k$ in place of $\phi$, $\beta$, and $\mu$, respectively.
We obtain a family $\mathcal F_{\mathrm{abs}}$ of at most $\beta'n$ disjoint $tk^2$-sets such that $J_k[A]$ contains a perfect matching for every $A\in\mathcal F_{\mathrm{abs}}$, and every $k$-set $S$ with $\vec i_{\mathcal P'}(S)\in I$ has at least $\phi n$ absorbing sets in $\mathcal F_{\mathrm{abs}}$.
Let $\mathcal F_0$ be obtained by removing the members that intersect $V(M_1)$.
Since $|V(M_1)|\le k^d\le k^{kr}$, every such $k$-set $S$ still has at least $\phi n-k^{kr}$ absorbing sets in $\mathcal F_0$.
Let $M_0$ be the matching obtained by taking a perfect matching inside each member of $\mathcal F_0$.
Thus $|M_0|\le tk\beta'n$.

Next we store some edges for each $k$-vector in $I$ for future use.
Choose a matching $M_2$ in $J_k[V\setminus V(M_0\cup M_1)]$ consisting of $\lfloor 2C\xi n\rfloor$ edges of each index vector in $I$.
Thus $|M_2|\le\binom{k+d-1}{k}\lfloor 2C\xi n\rfloor$.
This is possible since each $\vec v\in I$ is represented by at least $\mu n^k$ edges, while
\[
|V(M_0\cup M_1\cup M_2)|
\le tk^2\beta'n+k^d+k\binom{k+d-1}{k} \lfloor 2C\xi n\rfloor
<\mu n/(2r^{k-1})
\]
so fewer than $\mu n^k/2$ edges of any prescribed index vector meet the vertices already used.

We now extend $M_0\cup M_1\cup M_2$ to an $F$-balanced matching by adding a matching $M_3$.
For each distinct $\vec u\in I(F)$, let $m_{\vec u}$ denote its multiplicity in $I(F)$.
We add edges to $M_3$ until $M_0\cup M_1\cup M_2\cup M_3$ contains $m_{\vec u}|M_0\cup M_1\cup M_2|$ edges $e$ with $\vec i_{\mathcal P}(e)=\vec u$ for every such $\vec u$.
The resulting union is $F$-balanced and has $|I(F)|\,|M_0\cup M_1\cup M_2|\le2D_Ftk\beta'n$ edges.
To see that this can be done greedily, note that the degree condition gives at least $\frac1{k!}\prod_{j=0}^{k-1}\delta_j^F(J)>n^k/(2k^k)$ edges $e$ with $\vec i_{\mathcal P}(e)=\vec u$ for every $\vec u\in I(F)$.
Throughout the construction, at most $2D_Ftk^2\beta'n<\mu n/(2r^{k-1})$ vertices are used, and these meet fewer than $\mu n^k/2<n^k/(2k^k)$ edges of any prescribed index vector.

Let $\widetilde J:=J[V\setminus V(M_0\cup M_1\cup M_2\cup M_3)]$ and $\widetilde V_i:=V_i\cap V(\widetilde J)$ for each $i\in[r]$.
To show that the sets $\widetilde V_i$ have the same size, note that $|F|=k!|I(F)|$, counting multiplicities.
By uniformity, each coordinate of $\sum_{f\in F}\vec i(f)$ equals $k|F|/r$, and hence
\begin{equation}\label{eq:uniform_allocation_sum}
\sum_{\vec u\in I(F)}\vec u
=\frac1{k!}\sum_{f\in F}\vec i(f)
=\frac{k|I(F)|}{r}\vec1,
\end{equation}
where $\vec1$ is the all-ones vector in $\mathbb Z^r$. 
Since \(M_0\cup M_1\cup M_2\cup M_3\) is \(F\)-balanced, \eqref{eq:uniform_allocation_sum} implies that it covers the same number of vertices in each \(V_i\).
Thus the sets $\widetilde V_i$ have a common size, which we denote by $\widetilde n$.

We now verify that $\widetilde J$ satisfies the assumptions of Lemma~\ref{lem:almost_PM_for_k-complex}.
We have $r(n-\widetilde n)=k|M_0\cup M_1\cup M_2\cup M_3|\le2D_Ftk^2\beta'n<\mu n/(2r^{k-1})$.
Deleting $n-\widetilde n$ vertices from each $V_i$ decreases every prescribed extension degree by at most $n-\widetilde n$; together with $\mu\ll\gamma$, this gives
\[
\delta^F(\widetilde J)\ge
\left(\widetilde n,\left(\frac{k-1}{k}-2\gamma\right)\widetilde n,\ldots,\left(\frac1k-2\gamma\right)\widetilde n\right).
\]
For any $p\in[k-1]$ and sets $S_i\subseteq\widetilde V_i$ with $|S_i|=\lfloor p\widetilde n/k\rfloor$, extend each $S_i$ to a set $S_i'\subseteq V_i$ of size $\lfloor pn/k\rfloor$.
Writing $S:=\bigcup_{i=1}^rS_i$ and $S':=\bigcup_{i=1}^rS_i'$, we have $|S'\setminus S|\le r(n-\widetilde n)$.
Consequently,
\[
e(\widetilde J_{p+1}[S])
\ge e(J_{p+1}[S'])-r(n-\widetilde n)(rn)^p
\ge\frac{\sigma}{2}n^{p+1}
\ge\frac{\sigma}{2}\widetilde n^{p+1}.
\]
Applying Lemma~\ref{lem:almost_PM_for_k-complex} to $\widetilde J$ with $2\gamma$ and $\sigma/2$ in place of $\gamma$ and $\sigma$, respectively, we obtain an $F$-balanced matching $M_4$ leaving a set $U$ of at most $\xi\widetilde n\le\xi n$ uncovered vertices.

We next correct the index vector of the uncovered set.
Since $\vec i_{\mathcal P'}(V\setminus V(M_1))\in L$ and every edge of $M_2$ has its index vector in $I$, we have
\[
\vec i_{\mathcal P'}(U)
+\sum_{e\in M_0\cup M_3\cup M_4}\vec i_{\mathcal P'}(e)
=\vec i_{\mathcal P'}(V\setminus V(M_1\cup M_2))
\in L.
\]
Every edge of $J_k$ has its index vector in $L_{\mathcal P'}^F$, so this also gives $\vec i_{\mathcal P'}(U)\in L_{\mathcal P'}^F$.
The following claim follows by the same partial-sum argument used in the forward implication.

\begin{claim}\label{claim:delete_constant_edges_PF}
There exists a matching $M'\subseteq M_0\cup M_3\cup M_4$ with $|M'|\le q-1$ such that $\vec i_{\mathcal P'}(U\cup V(M'))\in L$.
\end{claim}

Let \(M'\) be as in Claim~\ref{claim:delete_constant_edges_PF} and set \(Y:=U\cup V(M')\).
Then \(\vec i_{\mathcal P'}(Y)\in L\) and \(|Y|\le\xi n+k(q-1)< 2\xi n\). 
By the choice of \(C\), we can write \(\vec i_{\mathcal P'}(Y)=\sum_{\vec v\in I}a_{\vec v}\vec v\) with integer coefficients satisfying \(|a_{\vec v}|\le C\|\vec i_{\mathcal P'}(Y)\|_1=C|Y|< 2C\xi n\). 
Noting that $a_{\vec v}$ may be negative, we write $a_{\vec v}=b_{\vec v}-c_{\vec v}$, where $b_{\vec v}$ and $c_{\vec v}$ are nonnegative integers, at least one of them is zero, and both are less than $2C\xi n$.
For each $\vec v\in I$, choose $c_{\vec v}$ edges of $M_2$ with index vector $\vec v$, and let $M_Y$ consist of all the edges so chosen.
Delete $M'$ and $M_Y$ from the current matching.
The uncovered vertices now form the set $Y\cup V(M_Y)$, and
\[
    \vec i_{\mathcal P'}(Y\cup V(M_Y))
    =\vec i_{\mathcal P'}(Y)+\sum_{\vec v\in I}c_{\vec v}\vec v
    =\sum_{\vec v\in I}b_{\vec v}\vec v.
\] 
Then we can partition $Y\cup V(M_Y)$ into $k$-sets, with exactly $b_{\vec v}$ of index vector $\vec v$ for each $\vec v\in I$. 
As $C$ and $|I|$ are bounded in terms of $k$ and $r$, the number of these $k$-sets is $\sum_{\vec v\in I}b_{\vec v}\le 2C|I|\xi n<\phi n/2$.

Among the deleted edges, only those in $M'\cap M_0$ can meet members of $\mathcal F_0$.
Each such edge lies in a single member of $\mathcal F_0$, so at most $q-1$ members meet the uncovered vertices.
Thus each of these $k$-sets has at least $\phi n-k^{kr}-(q-1)>\phi n/2$ absorbing sets in $\mathcal F_0$ disjoint from all uncovered vertices.
We may therefore choose a distinct absorbing set $A$ for each of these $k$-sets $S$ greedily.
Replacing the matching on each $A$ by a perfect matching on $A\cup S$ gives a perfect matching $M$ of $J_k$.

Finally, we verify that $M$ $\alpha$-represents $F$. 
Since $M$ contains all but at most $q-1$ edges of $M_4$, we have $|M\setminus M_4|\le |M_0\cup M_1\cup M_2\cup M_3|+|U|/k+q-1\le3D_Ftk\beta'n$.
Consequently, $|N_{\vec u}(M)-N_{\vec u}(M_4)|\le3D_Ftk\beta'n$ for every distinct $\vec u\in I(F)$.
Since $M_4$ is $F$-balanced, we have $N_{\vec u}(M_4)/m_{\vec u}=|M_4|/|I(F)|$, which is at least $rn/(2kD_F)$ by the preceding bounds.
As $m_{\vec u}\ge1$ and $\beta'\ll\alpha,1/k,1/r,1/D_F$, it follows that
\[
\left(1-\frac{\alpha}{3}\right)\frac{|M_4|}{|I(F)|}
\le\frac{N_{\vec u}(M)}{m_{\vec u}}
\le\left(1+\frac{\alpha}{3}\right)\frac{|M_4|}{|I(F)|}
\]
for every distinct $\vec u\in I(F)$.
Since $(1-\alpha/3)/(1+\alpha/3)\ge1-\alpha$, the matching $M$ $\alpha$-represents $F$, completing the proof.
\end{proof}

We finish by deducing the two special cases stated in Section~\ref{sec:main_results}.
\begin{proof}[Proofs of Theorems~\ref{thm:k_complex} and~\ref{thm:P_partite}]
For Theorem~\ref{thm:k_complex}, take $r=1$ and let $F$ consist of $k!$ copies of the unique function from $[k]$ to $[1]$.
Then $\delta^F(J)=\delta(J)$, every matching is $F$-balanced, and Lemma~\ref{lem:partition_PF} gives the required partition with $d\le k$.

For Theorem~\ref{thm:P_partite}, let $F$ consist of all injections from $[k]$ to $[r]$.
Then $F$ is uniform and connected, $\delta^F(J)=\delta^*(J)$, and $I(F)$ contains every $\mathcal P$-partite $k$-vector with multiplicity one.
Thus $\alpha$-representation is equivalent to $\alpha$-balancedness.
Lemma~\ref{lem:partition_PF} gives the required refinement with $d\le kr$ in time $O(n^{k2^k+1})$.

In either case, if the space-barrier alternative fails, Theorem~\ref{thm:main_structural_thm} gives the desired equivalence with solubility bound $k^{d-r}$.
The partial-sum argument in the forward implication reduces any solution to one of size at most $q-1<k^{d-r}$.
Since $d-r\le k-1$ in the first case and $d-r\le r(k-1)$ in the second, we may use the bounds $k^{k-1}$ and $k^{r(k-1)}$, respectively.
\end{proof}

\section{Conclusions and Declaration of AI Use}
The main results of this paper show that the series of characterization results of Keevash and Mycroft can be strengthened, that is, when the space-barrier alternative fails, our results characterize the existence of a perfect matching by a bounded solubility test.
In a companion paper \cite{HWZ} jointly with Bin Wang, we apply Theorem~\ref{thm:P_partite} to study the minimum partite codegree threshold for tetrahedron-factors in 4-partite 3-graphs and obtain a nearly tight result.

ChatGPT suggested a proof of Proposition \ref{pro:coset_group_PF} and was also used for checking the correctness and presentation of the manuscript.
All other parts of the manuscript are due to the human authors.

\bibliographystyle{abbrv}
\bibliography{references}

\end{document}